\documentclass[11pt]{article}
\usepackage[T1]{fontenc}
\usepackage{lmodern}
\usepackage{amsmath,amssymb,cite}
\usepackage{tikz,needspace}
\usepackage[a4paper,textwidth=16cm,textheight=24.85cm,centering]{geometry}
\usepackage[hidelinks]{hyperref}
\hypersetup{
  pdftitle={A proof of the Luo--Tian--Wu conjecture on connectivity-keeping trees},
  pdfauthor={Peichao Wei},
  pdfkeywords={connectivity, tree, bipartite graph, triangle-free graph}
}
\renewcommand{\baselinestretch}{1.035}
\AtBeginDocument{%
  \setlength{\abovedisplayskip}{7pt plus 2pt minus 2pt}%
  \setlength{\belowdisplayskip}{7pt plus 2pt minus 2pt}%
}
\newtheorem{corollary}{Corollary}[section]
\newtheorem{question}{Question}[section]
\newtheorem{knownthm}{Theorem}

\newtheorem{theorem}{Theorem}[section]
\newtheorem{lemma}{Lemma}[section]
\newtheorem{claim}{Claim}[section]
\newtheorem{conjecture}{Conjecture}[section]
\numberwithin{equation}{section}
\newenvironment{proof}[1][Proof]{\par\noindent\textbf{#1.}\enspace\ignorespaces}
  {\unskip\nobreak\hspace{.45em}\hfill\rule{0.55em}{0.55em}\par\smallskip}

\title{\vspace*{-0.85em}A proof of the Luo--Tian--Wu conjecture\\on connectivity-keeping trees}
\author{Peichao Wei\thanks{%
  \textit{E-mail}\enspace\href{mailto:wei229090@163.com}{wei229090@163.com}.
  Supported by the Postgraduate Research and Practice Innovation Program of Jiangsu Province (Grant No.~26CXJH3076).}\\[3pt]
  \small School of Mathematical Sciences, Nanjing Normal University, Nanjing 210023, China}
\date{}

\begin{document}
\maketitle
\vspace{-2.1em}

\begin{abstract}
Let $k$ be a positive integer and let $T$ be a tree with bipartition
$(A_0,A_1)$. Let $t=\max\{|A_0|,|A_1|\}$. We prove that every
$k$-connected bipartite graph $G$ with $\delta(G)\ge k+t$ contains
a subtree $T'\cong T$ such that $\kappa(G-V(T'))\ge k$.
This proves a conjecture of Luo, Tian and Wu~\cite{LTW}.
More generally, let $G$ be a $k$-connected bipartite graph with bipartition $(V_0,V_1)$.
If $d_G(v)\ge k+|A_{1-i}|$ for every $v\in V_i$, $i=0,1$, then $T$ has an embedding
$f$ in $G$ with $f(A_i)\subseteq V_i$ for $i=0,1$ and $\kappa(G-V(f(T)))\ge k$. If $\kappa(G)=k$ and $|V(T)|\ge2$,
then for every fragment $F$ of $G$ we can also require $f(V(T))\subseteq F$.

\end{abstract}

\section{Introduction}\label{sec:intro}

All graphs considered in this paper are finite, simple and undirected.
We follow Bondy and Murty~\cite{BM} for notation and terminology.
For a graph $G$, let $\delta(G)$ and $\kappa(G)$ denote its minimum
degree and connectivity, respectively. For $v\in V(G)$, let $N_G(v)$
be its neighborhood and let $d_G(v)=|N_G(v)|$. For $X\subseteq V(G)$,
let $G[X]$ be the subgraph induced by $X$, $G-X=G[V(G)\setminus X]$
and $N_G(X)=(\bigcup_{x\in X}N_G(x))\setminus X$. For
$X,Y\subseteq V(G)$ with $X\cap Y=\emptyset$, let
$e_G(X,Y)=|\{xy\in E(G):x\in X,\ y\in Y\}|$.
We use $\mathbin{\dot\cup}$ for disjoint union.

A graph $G$ is $k$-connected if $|V(G)|\ge k+1$ and $G-S$ is connected
for every $S\subseteq V(G)$ with $|S|<k$. A \emph{$k$-cutset} is a
vertex cut of order $k$. Let $S$ be a cutset of $G$ with $|S|=\kappa(G)$.
A set $F$ is an \emph{$S$-fragment} if $\emptyset\ne F\subsetneq V(G)\setminus S$
and $F$ is a union of vertex sets of components of $G-S$.
We also call $F$ a \emph{fragment} of $G$. Then $N_G(F)=S$ and
$F'=V(G)\setminus(F\cup S)$ is an $S$-fragment. We call $F,F'$
\emph{complementary fragments}.

An \emph{embedding} of a tree $T$ in $G$ is an injection
$f:V(T)\to V(G)$ such that $f(x)f(y)\in E(G)$ for all $xy\in E(T)$.
The copy $f(T)$ of $T$ need not be induced. We write $T$ for $V(T)$
when no confusion arises, $|T|$ for $|V(T)|$ and $G-T$ for $G-V(T)$.
If $|T|=1$, one part of the bipartition of $T$ is empty.

In 2010, Mader proved the following theorem.

\begin{knownthm}[Mader~\cite{Mader10}]\label{thm:mader-path}
Let $k\ge2$ and $m\ge1$ be integers. If $G$ is a $k$-connected graph with
$\delta(G)\ge\lfloor3k/2\rfloor+m-1$, then $G$ contains a path $P$ of
order $m$ such that $G-P$ is $k$-connected.
\end{knownthm}

Mader~\cite{Mader10} conjectured that Theorem~\ref{thm:mader-path} holds
for every tree of order $m$. Liu and Ning proved this conjecture.

\begin{knownthm}[Liu and Ning~\cite{LN}]\label{thm:ln-tree}
Let $k\ge2$ and let $T$ be a tree of order $m\ge1$. If $G$ is a
$k$-connected graph with $\delta(G)\ge\lfloor3k/2\rfloor+m-1$, then
$G$ contains a subtree $T'\cong T$ such that $G-T'$ is $k$-connected.
\end{knownthm}

\Needspace{5\baselineskip}
For paths in bipartite graphs, Luo, Tian and Wu obtained the following bound.

\begin{knownthm}[Luo, Tian and Wu~\cite{LTW}]\label{thm:ltw-path}
Let $k$ and $m$ be positive integers. If $G$ is a $k$-connected bipartite
graph with $\delta(G)\ge k+m$, then $G$ contains a path $P$ of order
$m$ such that $G-P$ is $k$-connected.
\end{knownthm}

Luo, Tian and Wu also proposed the following conjecture for trees.

\begin{conjecture}[Luo, Tian and Wu~\cite{LTW}]\label{conj:LTW}
Let $k$ be a positive integer and let $T$ be a tree with bipartition
$(X,Y)$. Let $t=\max\{|X|,|Y|\}$. If $G$ is a $k$-connected bipartite
graph with $\delta(G)\ge k+t$, then $G$ contains a subtree $T'\cong T$
such that $\kappa(G-V(T'))\ge k$.
\end{conjecture}

If $T$ is a path of order $m$, then $t=\lceil m/2\rceil$.
For odd $m$, the following theorem confirms Conjecture~\ref{conj:LTW} for paths.

\begin{knownthm}[Yang and Tian~\cite{YT}, Ji~\cite{Ji}]\label{thm:odd-path}
Let $k$ and $m$ be positive integers with $m$ odd. If $G$ is a
$k$-connected bipartite graph with $\delta(G)\ge k+\lceil m/2\rceil$,
then $G$ contains a path $P$ of order $m$ such that $G-P$ is $k$-connected.
\end{knownthm}

Ma, Liu, Zhang and Hong proved the following result for triangle-free
graphs. In particular, it confirms Conjecture~\ref{conj:LTW} for paths of
even order.

\begin{knownthm}[Ma, Liu, Zhang and Hong~\cite{MLZH}]\label{thm:mlzh}
Let $k\ge1$ and let $T$ be a path or a tree obtained from a path by
adding a leaf. Let $(X,Y)$ be the bipartition of $T$. If $G$ is a
$k$-connected triangle-free graph with $\delta(G)\ge k+\max\{|X|,|Y|\}$,
then $G$ contains a subtree $T'\cong T$ such that $G-T'$ is $k$-connected.
\end{knownthm}

For arbitrary trees, we recall two results for bipartite and triangle-free graphs, respectively.

\begin{knownthm}[Chu, Fujita, Park and Ryu~\cite{CFPR}]\label{thm:cfpr}
Let $k\ge1$ and let $T$ be a tree of order $m$ with bipartition $(X,Y)$.
If $G$ is a $k$-connected bipartite graph with
$\delta(G)\ge 2k+2m+\max\{|X|,|Y|\}-3$, then $G$ contains a subtree
$T'\cong T$ such that $G-T'$ is $k$-connected.
\end{knownthm}

\begin{knownthm}[Liu and Ning~\cite{LN}]\label{thm:ln-tf}
Let $k\ge2$ and let $T$ be a tree of order $m\ge2$. If $G$ is a
$k$-connected triangle-free graph with $\delta(G)\ge k+m-1$, then $G$
contains a subtree $T'\cong T$ such that $G-T'$ is $k$-connected.
\end{knownthm}

For $m\ge2$, the difference between $k+m-1$ and $k+t$ is
$\min\{|X|,|Y|\}-1$. In particular, the two bounds coincide for stars.

We use the following result for $k=1$ in the proof of Corollary~\ref{cor:local}.

\begin{knownthm}[Diwan and Tholiya~\cite{DT}]\label{thm:dt}
Let $T$ be a tree of order $m\ge1$. If $G$ is a connected graph with
$\delta(G)\ge m$, then $G$ contains a subtree $T'\cong T$ such that
$G-T'$ is connected.
\end{knownthm}

Let $(A_0,A_1)$ be the bipartition of $T$, $m=|T|$ and
$t=\max\{|A_0|,|A_1|\}$. For a bipartite graph $G$ with bipartition
$(V_0,V_1)$, we give a degree bound on each $V_i$ in terms of
$|A_{1-i}|$. Hong, Wu and Liu~\cite{HWL} proved the
following theorem for $1\le k\le3$. We prove it for all $k\ge1$.

\begin{theorem}\label{th:bip}
Let $k\ge1$, let $T$ be a tree with bipartition $(A_0,A_1)$ and let
$G$ be a $k$-connected bipartite graph with bipartition $(V_0,V_1)$.
If $d_G(v)\ge k+|A_{1-i}|$ for every $v\in V_i$ and $i=0,1$,
then $T$ has an embedding $f$ in $G$ such that $f(A_i)\subseteq V_i$
for $i=0,1$ and $G-f(T)$ is $k$-connected.
\end{theorem}

Since $|A_{1-i}|\le t$ for $i=0,1$, Theorem~\ref{th:bip} implies
Conjecture~\ref{conj:LTW}. Let $G$ be the complete bipartite graph
with $|V_i|=k+|A_i|$ for $i=0,1$. Then $d_G(v)=k+|A_{1-i}|$
for $v\in V_i$. If $|A_0|\ne|A_1|$, then $\delta(G)<k+t$.

Both degree bounds in Theorem~\ref{th:bip} are best possible for $m\ge2$.
Indeed, let $G$ be the complete bipartite graph with $|V_0|=k+|A_0|$
and $|V_1|=k+|A_1|-1$. Then $\kappa(G)\ge k$,
$d_G(v)=k+|A_1|-1$ for $v\in V_0$ and $d_G(v)=k+|A_0|$ for $v\in V_1$.
For every embedding $f$ of $T$ with $f(A_i)\subseteq V_i$ for $i=0,1$,
we have $G-f(T)\cong K_{k,k-1}$ and hence $\kappa(G-f(T))<k$.
By symmetry, the bound $d_G(v)\ge k+|A_0|$ for $v\in V_1$ is also best possible.
Luo, Tian and Wu~\cite{LTW} used $K_{k+t-1,k+t-1}$ to show that
the bound in Conjecture~\ref{conj:LTW} is best possible.

We adapt the argument of Liu and Ning~\cite{LN}.
Given an $S$-fragment $F$ in the proof, we use Lemma~\ref{l:feas}
to choose $W\subsetneq F$ such that $S$ is well-linked in $G[W\cup S]$
and $|N_G(v)\cap(W\cup S)|\le k$ for all $v\in F\setminus W$.
We then use Lemma~\ref{lem:tree} to embed $T$ again with $A_i$ mapped
into $V_i$ for $i=0,1$.
In Section~\ref{sec:conclusion} we show that for $\kappa(G)=k$ and
$m\ge2$ the copy can be chosen in any fragment of $G$.

\section{Preliminaries}\label{sec:preliminaries}

A \emph{separation} of a graph $H$ is a triple $(X_1,X_2,X_3)$ such that $V(H)=X_1\cup X_2\cup X_3$, $X_i\cap X_j=\emptyset$ for $i\ne j$, and $e_H(X_1,X_3)=0$.
Any of the three sets may be empty. If $X_1\ne\emptyset$ and
$X_3\ne\emptyset$, then $X_2$ is a cutset of $H$.

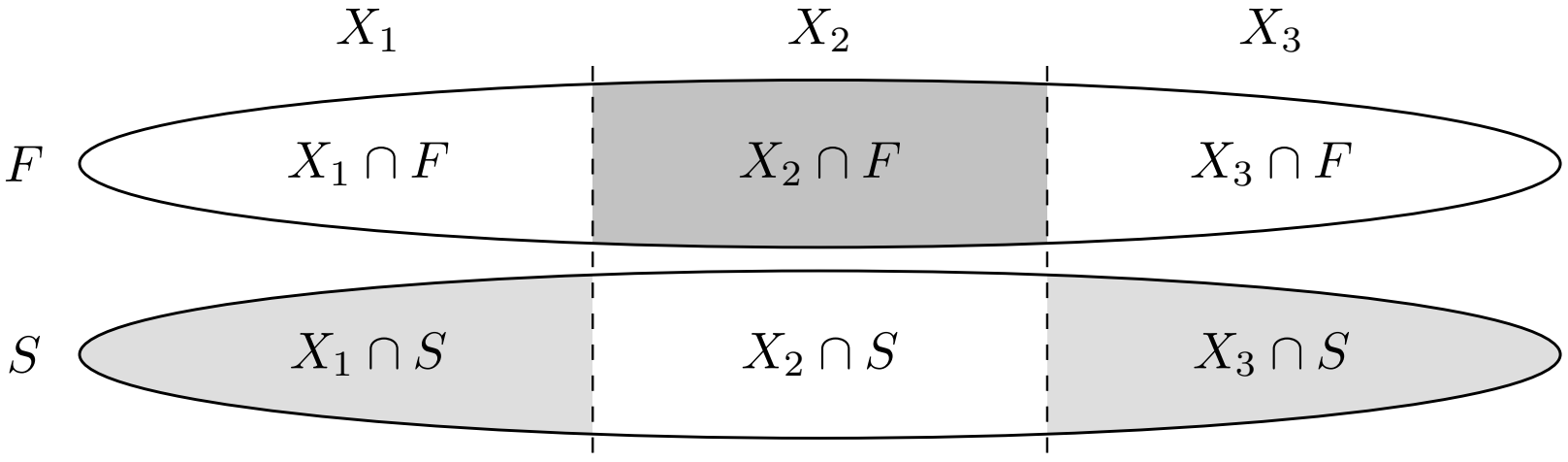
\begin{figure}[!htb]
\centering
\begin{tikzpicture}[x=1cm,y=1cm,font=\small,line width=.55pt]
  % The two rows are disjoint. The dashed lines separate X_1, X_2 and X_3.
  \begin{scope}
    \clip (0,.65) ellipse [x radius=5.05,y radius=.57];
    \fill[black!24] (-1.55,.05) rectangle (1.55,1.25);
  \end{scope}
  \begin{scope}
    \clip (0,-.65) ellipse [x radius=5.05,y radius=.57];
    \fill[black!13] (-5.1,-1.25) rectangle (-1.55,-.05);
    \fill[black!13] (1.55,-1.25) rectangle (5.1,-.05);
  \end{scope}
  \foreach \y/\row in {.65/F,-.65/S}{
    \draw (0,\y) ellipse [x radius=5.05,y radius=.57];
    \node at (-5.43,\y) {$\row$};
  }
  \foreach \x in {-1.55,1.55}
    \draw[dashed,line width=.45pt] (\x,-1.32) -- (\x,1.37);
  \foreach \x/\partname in {-3.08/{X_1},0/{X_2},3.08/{X_3}}{
    \node at (\x,1.56) {$\partname$};
    \node at (\x,.65) {$\partname\cap F$};
    \node at (\x,-.65) {$\partname\cap S$};
  }
\end{tikzpicture}
\caption{The shaded sets are $X_1\cap S$, $X_2\cap F$ and $X_3\cap S$ in~\eqref{e:feas}.}
\label{fig:feas}
\end{figure}

Let $S\subseteq V(G)$ with $|S|=k\ge1$. For $F\subseteq V(G)\setminus S$,
let $G_F=G[F\cup S]$. We say that $F$ is \emph{$S$-feasible} if
every separation $(X_1,X_2,X_3)$ of $G_F$ satisfies
\begin{equation}\label{e:feas}
 |X_2\cap F|\ge\min\{|X_1\cap S|,|X_3\cap S|\}.
\end{equation}
Equivalently, $S$ is well-linked in $G_F$ in the sense of Liu
and Ning~\cite{LN} (see Figure~\ref{fig:feas}).

Let $F_0\subseteq F\subseteq V(G)\setminus S$ and suppose that $F_0$
is $S$-feasible. For any separation $(X_1,X_2,X_3)$ of $G_F$,
let $Y_i=X_i\cap(F_0\cup S)$ for $i=1,2,3$. Then $(Y_1,Y_2,Y_3)$ is
a separation of $G_{F_0}$ and $|X_2\cap F|\ge |Y_2\cap F_0|\ge\min\{|X_1\cap S|,|X_3\cap S|\}$.
Thus $F$ is $S$-feasible.

Let $Z_F=\{v\in F:d_{G_F}(v)=k\}$. The proof of the following lemma
is based on that of Liu and Ning~\cite{LN}.

\begin{lemma}\label{l:feas}
Let $G$ be triangle-free, let $S\subseteq V(G)$ with $|S|=k\ge1$,
and let $F$ be $S$-feasible. Suppose that $E(G[F])\ne\emptyset$,
$d_{G_F}(v)\ge k$ for all $v\in F$ and $E(G[Z_F])=\emptyset$.
Then there is an $S$-feasible set $W\subsetneq F$ such that $|N_G(v)\cap(W\cup S)|\le k$ for all $v\in F\setminus W$.
\end{lemma}

\begin{proof}
If $k=1$, let $W=\emptyset$. Since $|S|=1$, we have
$\min\{|X_1\cap S|,|X_3\cap S|\}=0$ for every separation $(X_1,X_2,X_3)$
of $G_W$. Thus $W$ is $S$-feasible and $|N_G(v)\cap(W\cup S)|\le1$ for all $v\in F$.

Let $k\ge2$. Until the end of Claim~\ref{cl:degree}, we consider an arbitrary $S$-feasible set $F$.
Let $\mathcal T_F$ be the set of all separations $(X_1,X_2,X_3)$
of $G_F$ for which equality holds in~\eqref{e:feas}.
For $(X_1,X_2,X_3)\in\mathcal T_F$ and $v\in X_2\cap F$, we have $N_G(v)\cap X_1\ne\emptyset$ and $N_G(v)\cap X_3\ne\emptyset$.
Indeed, if $N_G(v)\cap X_1=\emptyset$, then
$(X_1,X_2\setminus\{v\},X_3\cup\{v\})$ is a separation of $G_F$.
Since $v\notin S$, \eqref{e:feas} gives $|X_2\cap F|-1\ge\min\{|X_1\cap S|,|X_3\cap S|\}=|X_2\cap F|$,
a contradiction. By symmetry, we also have $N_G(v)\cap X_3\ne\emptyset$.

Let $(A_i,B_i,C_i)\in\mathcal T_F$ for $1\le i\le r$ and let
$R=\bigcup_{i=1}^r A_i$. Following Liu and Ning~\cite{LN}, we show that
\begin{equation}\label{e:union}
 |N_{G_F}(R)\cap F|\le |R\cap S|.
\end{equation}
Let $R_0=\emptyset$ and $R_i=\bigcup_{j=1}^i A_j$ for $1\le i\le r$.
For $A\subseteq V(G_F)$, let $\Gamma(A)=(A\cup N_{G_F}(A))\cap F$.
Since $|\Gamma(R)|=|R\cap F|+|N_{G_F}(R)\cap F|$, it suffices to prove
$|\Gamma(R)|\le |R|$.

Fix $1\le i\le r$. Let $I=R_{i-1}\cap A_i$ and $Y=N_{G_F}(I)$.
Since $e_G(A_i,C_i)=0$, we have $C_i\subseteq V(G_F)\setminus(I\cup Y)$.
Applying~\eqref{e:feas} to $(I,Y,V(G_F)\setminus(I\cup Y))$ gives
$|Y\cap F|\ge\min\{|I\cap S|,|C_i\cap S|\}$.
Since $|B_i\cap F|=\min\{|A_i\cap S|,|C_i\cap S|\}$, we obtain
$|B_i\cap F|-|Y\cap F|\le |(A_i\setminus I)\cap S|$.
Since $\Gamma(I)\subseteq\Gamma(A_i)$ and $N_{G_F}(A_i)\subseteq B_i$, we have
$|\Gamma(A_i)\setminus\Gamma(I)|\le |(A_i\setminus I)\cap F|+|B_i\cap F|-|Y\cap F|\le |A_i\setminus I|$.

Since $R_i=R_{i-1}\cup A_i$ and $I\subseteq R_{i-1}$, we have
$\Gamma(R_i)\setminus\Gamma(R_{i-1})\subseteq\Gamma(A_i)\setminus\Gamma(I)$.
Thus $|\Gamma(R_i)\setminus\Gamma(R_{i-1})|\le |A_i\setminus I|=|R_i\setminus R_{i-1}|$.
Since $\Gamma(R_0)=\emptyset$ and $R_r=R$, we obtain
$|\Gamma(R)|\le\sum_{i=1}^r|R_i\setminus R_{i-1}|=|R|$, proving~\eqref{e:union}.

For $u\in F$, let $\mathcal A_F(u)=\{(X_1,X_2,X_3)\in\mathcal T_F:u\in X_2\}$. Then
\begin{equation}\label{e:free}
 F\setminus\{u\}\text{ is }S\text{-feasible}
 \quad\Longleftrightarrow\quad \mathcal A_F(u)=\emptyset.
\end{equation}
Indeed, if $(X_1,X_2,X_3)\in\mathcal A_F(u)$, then
$(X_1,X_2\setminus\{u\},X_3)$ is a separation of $G_F-u$ with
$|(X_2\setminus\{u\})\cap F|=\min\{|X_1\cap S|,|X_3\cap S|\}-1$.
Conversely, let $(Y_1,Y_2,Y_3)$ be a separation of $G_F-u$ with
$|Y_2\cap F|<\min\{|Y_1\cap S|,|Y_3\cap S|\}$. By~\eqref{e:feas},
$|Y_2\cap F|+1=\min\{|Y_1\cap S|,|Y_3\cap S|\}$, so
$(Y_1,Y_2\cup\{u\},Y_3)\in\mathcal A_F(u)$.

For each $u\in F$, let $C_F(u)=\{w\in F:\mathcal A_F(w)\subseteq\mathcal A_F(u)\}$.

\begin{claim}\label{cl:boundary}
Let $u\in F$, let $Q$ be the vertex set of the component of
$G[C_F(u)]$ containing $u$, and let $B=N_{G_F}(Q)$. Then $|B|\le k$
and for every $(X_1,X_2,X_3)\in\mathcal T_F$, $|Q\cap X_2|+|B\setminus X_3|\le k$.
\end{claim}

\begin{proof}
For each $w\in B\cap F$, we have $w\notin C_F(u)$, since $w$ has a neighbor in $Q$ and $w\notin Q$. Choose
$(Y_1^w,Y_2^w,Y_3^w)\in\mathcal A_F(w)\setminus\mathcal A_F(u)$.
Then $Y_2^w\cap C_F(u)=\emptyset$. Since $G[Q]$ is connected and
$e_G(Y_1^w,Y_3^w)=0$, we may assume $Q\subseteq Y_1^w$.
Thus $Y_3^w\cap(Q\cup B)=\emptyset$ and $N_G(w)\cap Y_3^w\ne\emptyset$.

Fix $(X_1,X_2,X_3)\in\mathcal T_F$ and let $R=X_3\cup\bigcup_{w\in B\cap F}Y_3^w$. Since
$(X_3,X_2,X_1)\in\mathcal T_F$ and $(Y_3^w,Y_2^w,Y_1^w)\in\mathcal T_F$
for $w\in B\cap F$, \eqref{e:union} applies to $R$. Since
$N_G(v)\cap X_3\ne\emptyset$ for every $v\in Q\cap X_2$, we have $(Q\cap X_2)\cup((B\setminus X_3)\cap F)\subseteq N_{G_F}(R)\cap F$.
Since $R\cap(B\setminus X_3)=\emptyset$, it follows that $|Q\cap X_2|+|(B\setminus X_3)\cap F| \le |R\cap S|\le k-|(B\setminus X_3)\cap S|$.
Hence $|Q\cap X_2|+|B\setminus X_3|\le k$.
Taking $(X_1,X_2,X_3)=(F\cup S,\emptyset,\emptyset)$
gives $|B|\le k$.
\end{proof}

\begin{claim}\label{cl:degree}
Suppose that $F$ is $S$-feasible and no $F_0\subsetneq F$ is $S$-feasible.
Let $D\subseteq F$ with $C_F(u)\subseteq D$ for every $u\in D$.
If $d_{G_F}(u)\ge k$ for all $u\in D$ and $E(G[D\cap Z_F])=\emptyset$,
then $D\subseteq Z_F$.
\end{claim}

\begin{proof}
Write $d(v)=d_{G_F}(v)$. Suppose that $D\setminus Z_F\ne\emptyset$.
Choose $u\in D\setminus Z_F$ with $|\mathcal A_F(u)|$ minimum.
Let $Q,B$ be as in Claim~\ref{cl:boundary}. Since
$d(u)>k\ge |B|$, choose $x\in N_G(u)\cap Q$.
As $Q\subseteq D$ and $G$ is triangle-free, $2k<d(u)+d(x)=|N_{G_F}(u)\cup N_{G_F}(x)|\le |Q|+|B|\le |Q|+k$.

Choose $w\in Q$ with $d(w)$ minimum. By~\eqref{e:free}, choose
$(X_1,X_2,X_3)\in\mathcal A_F(w)\subseteq\mathcal A_F(u)$.
For each $v\in Q\setminus Z_F$, we have $\mathcal A_F(v)\subseteq\mathcal A_F(u)$
and $|\mathcal A_F(v)|\ge|\mathcal A_F(u)|$ by the choice of $u$.
Thus $\mathcal A_F(v)=\mathcal A_F(u)$ and $Q\setminus Z_F\subseteq X_2$.
Since $|Q|>k\ge |X_2\cap F|$, choose $z\in Q\setminus X_2$, say
$z\in X_1$. Then $z\in Z_F$ and $k\le d(w)\le d(z)=k$. Since $E(G[D\cap Z_F])=\emptyset$
and $e_G(X_1,X_3)=0$, we have $N_{G_F}(z)\subseteq ((Q\cap X_2)\setminus\{w\})\cup(B\setminus X_3)$.
By Claim~\ref{cl:boundary},
$k=d(z)\le |Q\cap X_2|-1+|B\setminus X_3|\le k-1$, a contradiction.
\end{proof}

Now let $F$ satisfy the hypotheses of Lemma~\ref{l:feas}. Choose an
$S$-feasible set $W\subseteq F$ with $|W|$ minimum and, subject to
this, $|E(G_W)|$ maximum. If $W=F$, then Claim~\ref{cl:degree}
with $D=F$ gives $F=Z_F$, contrary to $E(G[F])\ne\emptyset$.

Suppose that $|N_G(v)\cap(W\cup S)|>k$ for some $v\in F\setminus W$.
Let $F^*=W\cup\{v\}$ and $C=C_{F^*}(v)$. Since $W$ is $S$-feasible,
so is $F^*$. By~\eqref{e:free}, $\mathcal A_{F^*}(v)=\emptyset$ and $C=\{x\in F^*:F^*\setminus\{x\}\text{ is }S\text{-feasible}\}$.
For every $x\in C$, the choice of $W$ gives $d_{G_{F^*}}(x)-d_{G_{F^*}}(v)=|E(G_W)|-|E(G_{F^*}-x)|\ge0$.
Let $H=G_{F^*}$ and let $Q$ be the vertex set of the component of
$G[C]$ containing $v$. By Claim~\ref{cl:boundary}, $|N_H(Q)|\le k<d_H(v)$,
so we may choose $x\in N_H(v)\cap Q$. Since $N_H(v)\cap N_H(x)=\emptyset$,
we have $|Q|+k\ge d_H(v)+d_H(x)\ge2k+2$.
Thus $|Q|\ge k+2$. Since $G$ is triangle-free, there exist distinct
$y,z\in Q$ with $yz\notin E(G)$.

Let $I=F^*\setminus\{y\}$ and $D=C\setminus\{y\}$. Then $I$ is
$S$-feasible and $|I|=|W|$. By the choice of $W$, no proper subset of $I$
is $S$-feasible. For each $w\in I\setminus D$, choose
$(X_1,X_2,X_3)\in\mathcal A_{F^*}(w)$. Since $X_2\cap C=\emptyset$, $(X_1\setminus\{y\},X_2,X_3\setminus\{y\})\in\mathcal A_I(w)\setminus\mathcal A_I(u)$ for all $u\in D$.
Hence $C_I(u)\subseteq D$ for all $u\in D$.
For each $u\in D$, we have $d_H(u)>k$ and $d_{G_I}(u)=d_H(u)-|N_H(u)\cap\{y\}|\ge k$.
Equality implies $uy\in E(G)$, so $D\cap Z_I\subseteq N_G(y)$.
Since $G$ is triangle-free, $E(G[D\cap Z_I])=\emptyset$.
Claim~\ref{cl:degree} now gives $d_{G_I}(z)=k$.
But $yz\notin E(G)$, so $d_{G_I}(z)=d_H(z)>k$, a contradiction.
\end{proof}

\Needspace{9\baselineskip}
We prove the following lemma in Appendix~\ref{app:proof}.

\begin{lemma}\label{lem:tree}
Let $T$ be a tree with bipartition $(A_0,A_1)$ and let $P$ be a nonempty
subtree of $T$. Let $L$ be a bipartite graph with bipartition $(B_0,B_1)$
such that $T-P\subseteq L$. Let $X=V(T)\setminus V(P)$ and $U=V(L)\setminus X$.
Suppose that $U\ne\emptyset$ and, for $i=0,1$, $A_i\cap X\subseteq B_i$ and $d_L(u)\ge |A_{1-i}|$ for all $u\in U\cap B_i$.
Then $T$ has an embedding $f$ in $L$ such that $f(A_i)\subseteq B_i$
for $i=0,1$, $f(P)\subseteq U$, and $f(x)\in U\cup\{x\}$ for every $x\in X$.
\end{lemma}

\section{Proof of Theorem~\ref{th:bip}}\label{sec:proof}

Let $m=|T|$. We consider only embeddings $f$ of $T$ in $G$ with
$f(A_i)\subseteq V_i$ for $i=0,1$. By Lemma~\ref{lem:tree} with $P=T$
and $L=G$, such an embedding exists.
Suppose that $\kappa(G-T_1)<k$ for every copy $T_1=f(T)$.
For $v\in V_i$ we have
$|N_G(v)\cap T_1|\le |A_{1-i}|\le d_G(v)-k$.
For each $xy\in E(G)$, $N_G(x)\cap N_G(y)=\emptyset$, so
$|V(G)|\ge d_G(x)+d_G(y)\ge2k+m$.

\begin{claim}\label{cl:frag}
For each $T_1$, there is a nonempty subtree $P$ of $T_1$ such that
$H=G-(T_1\setminus P)$ is $k$-connected and has a $k$-cutset $S$
with $S\cap P\ne\emptyset$.
\end{claim}

\begin{proof}
Since $G$ is $k$-connected, we may choose a nonempty subtree $P$ of
$T_1$ of minimum order such that $H=G-(T_1\setminus P)$ is $k$-connected.
Let $p\in P$ with $d_P(p)\le1$.
Then $\kappa(H-p)<k$ by the choice of $P$ if $|P|\ge2$ and by
$\kappa(G-T_1)<k$ if $|P|=1$. Since $|V(H-p)|\ge2k\ge k+1$,
there is a set $S_0\subseteq V(H-p)$ with $|S_0|<k$ such that
$(H-p)-S_0$ is disconnected. Then $S=S_0\cup\{p\}$ is a cutset of $H$.
Since $H$ is $k$-connected, $k\le |S|=|S_0|+1\le k$.
\end{proof}

Among all choices of $T_1,P,S$ in Claim~\ref{cl:frag} and all
$S$-fragments $F$ of $H$, choose $T_1,P,S,F$ with $|F\setminus P|$
minimum. Let $X=T_1\setminus P$, $F'=V(H)\setminus(F\cup S)$ and
$p\in S\cap P$. For $v\in F$ we have $|N_G(v)\cap((F\cup S)\setminus P)|=d_G(v)-|N_G(v)\cap T_1|\ge k$.
Since $|S\setminus P|<k$, we have $E(G[F])\ne\emptyset$.
For $xy\in E(G[F])$, $N_G(x)\cap N_G(y)=\emptyset$ and
$N_H(x)\cup N_H(y)\subseteq F\cup S$. Since each vertex of $X$ is adjacent to at most one of $x,y$, we have $|F|+k\ge d_H(x)+d_H(y)\ge d_G(x)+d_G(y)-|X|\ge 2k+|P|$.
Thus $|F|\ge k+|P|$. For $v\in F$, we have $d_{G_F}(v)=d_H(v)\ge k$.
Since $d_H(x)+d_H(y)\ge 2k+|P|>2k$ for every $xy\in E(G[F])$,
we have $E(G[Z_F])=\emptyset$.

We show that $F$ is $S$-feasible. Let $(X_1,X_2,X_3)$ be a separation
of $G_F$. If $F\subseteq X_2$, then
$|X_2\cap F|=|F|\ge k\ge\min\{|X_1\cap S|,|X_3\cap S|\}$.
Otherwise, by symmetry, we may assume $X_1\cap F\ne\emptyset$.
Since $N_H(X_1\cap F)\subseteq(X_2\cap F)\cup(S\setminus X_3)$ and
$F'\ne\emptyset$, we have $k\le |N_H(X_1\cap F)|\le |X_2\cap F|+k-|X_3\cap S|$.
Thus $|X_2\cap F|\ge |X_3\cap S|$, as required in~\eqref{e:feas}.

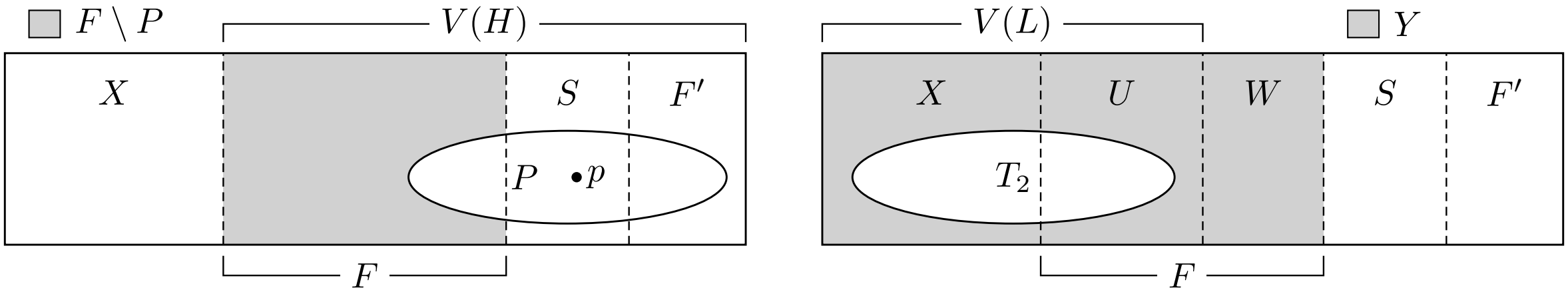
\begin{figure}[!htb]
\centering
\begin{tikzpicture}[x=1cm,y=1cm,font=\small,line width=.55pt,
  every node/.style={inner sep=1pt},
  partition/.style={line width=.45pt,dash pattern=on 2.5pt off 1.6pt},
  span/.style={line width=.45pt},
  key/.style={draw,fill=black!18,line width=.4pt}]
  % The right panel splits F into U and W.
  \foreach \offset in {0,8.12}{
    \begin{scope}[xshift=\offset cm]
      \ifdim\offset pt=0pt
        \fill[black!18] (2.17,0) rectangle (4.98,1.90);
        \draw[fill=white] (5.59,.67) ellipse [x radius=1.58,y radius=.46];
      \else
        \fill[black!18] (0,0) rectangle (4.98,1.90);
        \draw[fill=white] (1.90,.67) ellipse [x radius=1.60,y radius=.46];
        \draw[partition] (3.78,0) -- (3.78,1.90);
      \fi
      \draw (0,0) rectangle (7.36,1.90);
      \foreach \x in {2.17,4.98,6.20}
        \draw[partition] (\x,0) -- (\x,1.90);
      \node at (1.085,1.51) {$X$};
      \node at (5.59,1.51) {$S$};
      \node at (6.78,1.51) {$F'$};
      \draw[span] (2.17,-.11) |- (3.575,-.305) -| (4.98,-.11);
      \node[fill=white,inner xsep=3pt] at (3.575,-.305) {$F$};
      \ifdim\offset pt=0pt
        \node at (5.16,.67) {$P$};
        \fill (5.68,.67) circle[radius=1.45pt] node[right=1.7pt] {$p$};
        \draw[span] (2.17,2.01) |- (4.76,2.19) -| (7.36,2.01);
        \node[fill=white,inner xsep=3pt] at (4.765,2.19) {$V(H)$};
        \draw[key] (.24,2.055) rectangle (.55,2.325);
        \node[anchor=west] at (.65,2.19) {$F\setminus P$};
      \else
        \node at (2.975,1.51) {$U$};
        \node at (4.38,1.51) {$W$};
        \node[fill=white] at (1.90,.67) {$T_2$};
        \draw[span] (0,2.01) |- (1.89,2.19) -| (3.78,2.01);
        \node[fill=white,inner xsep=3pt] at (1.89,2.19) {$V(L)$};
        \draw[key] (5.22,2.055) rectangle (5.53,2.325);
        \node[anchor=west] at (5.63,2.19) {$Y$};
      \fi
    \end{scope}
  }
\end{tikzpicture}
\caption{The shaded sets are $F\setminus P$ and $Y$, respectively. The positions of $P$ and $T_2$ are schematic.}
\label{fig:frag}
\end{figure}

By Lemma~\ref{l:feas}, there is an $S$-feasible set $W\subsetneq F$
such that $|N_G(u)\cap(W\cup S)|\le k$ for every $u\in F\setminus W$.
Let $U=F\setminus W$ and $L=G[U\cup X]$. Since $e_G(F,F')=0$,
for $u\in U\cap V_i$ we have $d_L(u)=d_G(u)-|N_G(u)\cap(W\cup S)|\ge |A_{1-i}|$.
Since $T_1-P\subseteq L$, Lemma~\ref{lem:tree} gives an embedding
$g$ of $T_1$ in $L$ with $g(T_1\cap V_i)\subseteq V_i$ for $i=0,1$.
Thus $T_2=g(T_1)$ is a copy of $T$ with $(g\circ f)(A_i)\subseteq V_i$
for $i=0,1$, where $T_1=f(T)$. Let $Y=(F\cup X)\setminus T_2$. Then
$W\subseteq Y$ and $V(G)\setminus T_2=Y\mathbin{\dot\cup} S\mathbin{\dot\cup} F'$
(see Figure~\ref{fig:frag}). Since $p\in S\cap P$, we have
\begin{equation}\label{eq:smaller}
 |Y|=|F|+|X|-m=|F|-|P|<|F\setminus P|.
\end{equation}

Apply Claim~\ref{cl:frag} to $T_2$. Let $P_2,S_2$ be as in the claim,
and let $F_2,F_2'$ be complementary $S_2$-fragments of $G-(T_2\setminus P_2)$.
Let $(X_1,X_2,X_3)=(F_2\setminus P_2,\ S_2\setminus P_2,\ F_2'\setminus P_2)$.
Then $(X_1,X_2,X_3)$ is a separation of $G-T_2$ and $|X_2|<k$ since
$S_2\cap P_2\ne\emptyset$. We may assume $|X_1\cap S|\le |X_3\cap S|$.
Let $Y_i=X_i\cap(W\cup S)$ for $i=1,2,3$. Then $(Y_1,Y_2,Y_3)$ is a
separation of $G_W$. Since $W$ is $S$-feasible and $W\subseteq Y$,
\begin{equation}\label{eq:control}
 |X_1\cap S|=|Y_1\cap S|\le |Y_2\cap W|=|X_2\cap W|\le |X_2\cap Y|.
\end{equation}

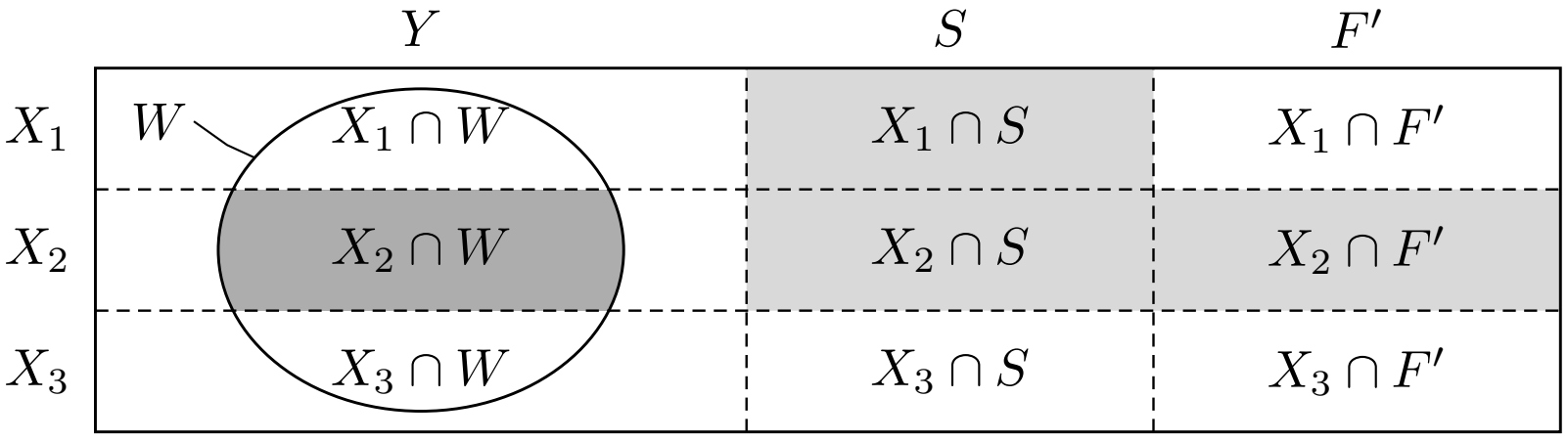
\begin{figure}[!htb]
\centering
\begin{tikzpicture}[x=1cm,y=1cm,font=\small,line width=.55pt,
  every node/.style={inner sep=1pt},
  partition/.style={line width=.45pt,dash pattern=on 2.5pt off 1.6pt}]
  % Columns Y, S, F' and rows X_1, X_2, X_3.
  % The light cells form (X_1 intersect S) union (X_2 intersect (S union F')).
  % Dark cell: $X_2\cap W\subseteq X_2\cap Y$.
  \fill[black!15] (0,.82) -- (0,2.46) -- (2.75,2.46)
    -- (2.75,1.64) -- (5.50,1.64) -- (5.50,.82) -- cycle;
  \begin{scope}
    \clip (-2.20,1.23) ellipse [x radius=1.37,y radius=1.09];
    \fill[black!32] (-4.40,.82) rectangle (0,1.64);
  \end{scope}
  \draw (-4.40,0) rectangle (5.50,2.46);
  \foreach \x in {0,2.75}
    \draw[partition] (\x,0) -- (\x,2.46);
  \foreach \y in {.82,1.64}
    \draw[partition] (-4.40,\y) -- (5.50,\y);
  \draw (-2.20,1.23) ellipse [x radius=1.37,y radius=1.09];
  \node at (-2.20,2.73) {$Y$};
  \node at (1.375,2.73) {$S$};
  \node at (4.125,2.73) {$F'$};
  \foreach \y/\partname in {2.05/{X_1},1.23/{X_2},.41/{X_3}}{
    \node at (-4.79,\y) {$\partname$};
    \node at (-2.20,\y) {$\partname\cap W$};
    \node at (1.375,\y) {$\partname\cap S$};
  }
  \node (wlabel) at (-3.97,2.10) {$W$};
  \draw[line width=.4pt] (wlabel.east) -- (-3.51,1.94) -- (-3.323,1.854);
  \node at (4.125,2.05) {$X_1\cap F'$};
  \node at (4.125,1.23) {$X_2\cap F'$};
  \node at (4.125,.41) {$X_3\cap F'$};
\end{tikzpicture}
\caption{The dark region is $X_2\cap W$. The light region is $(X_1\cap S)\cup(X_2\setminus Y)$.}
\label{fig:cut}
\end{figure}

Suppose that $F'\cap X_1\ne\emptyset$. Since $e_G(F,F')=0$, we have
$N_H(F'\cap X_1)\subseteq F'\cup S\subseteq V(G)\setminus V(T_2)$.
Since $e_G(X_1,X_3)=0$, it follows that $N_H(F'\cap X_1)\subseteq(X_1\cap S)\cup(X_2\setminus Y)$
(see Figure~\ref{fig:cut}). Since $F\ne\emptyset$ and $\kappa(H)=k$,
we have $|N_H(F'\cap X_1)|\ge k$. But by~\eqref{eq:control},
$|N_H(F'\cap X_1)|\le |X_1\cap S|+|X_2|-|X_2\cap Y|\le |X_2|<k$,
a contradiction. Thus $F'\cap X_1=\emptyset$ and $X_1\subseteq Y\cup S$.

Since $X_1\cap X_2=\emptyset$, \eqref{eq:control} gives
$|X_1|\le |Y|-|X_2\cap Y|+|X_1\cap S|\le |Y|$.
By~\eqref{eq:smaller}, $|F_2\setminus P_2|=|X_1|<|F\setminus P|$,
contrary to the choice of $T_1,P,S,F$.
\hfill\rule{0.55em}{0.55em}

\Needspace{10\baselineskip}
\section{Concluding remarks}\label{sec:conclusion}

Under the hypotheses of Theorem~\ref{thm:mlzh}, Ma, Liu, Zhang and Hong~\cite{MLZH}
also showed that if $\kappa(G)=k$, then $T'$ can be chosen in any
inclusion-minimal fragment of $G$. Every fragment contains such a fragment.
We give two results for arbitrary trees.

\begin{corollary}\label{cor:local}
Let $\kappa(G)=k\ge1$, let $F$ be a fragment of $G$ and let $T$ be
a tree of order $m\ge1$. Then the following hold.

\par (i) If $G$ and $T$ satisfy the hypotheses of Theorem~\ref{th:bip} and $\delta(G)\ge k+1$,
then $T$ has an embedding $f$ in $G[F]$ with $f(A_i)\subseteq V_i$
for $i=0,1$ and $\kappa(G-f(T))\ge k$.

\par (ii) If $G$ is triangle-free, $m\ge2$ and $\delta(G)\ge k+m-1$,
then $G[F]$ contains a subtree $T'\cong T$ such that $\kappa(G-T')\ge k$.
\end{corollary}

For $m\ge2$, the degree bounds in Theorem~\ref{th:bip} imply $\delta(G)\ge k+1$, since $|A_i|\ge1$ for $i=0,1$.

\begin{proof}
Let $S=N_G(F)$. If $G[F]$ is disconnected, let $F_0$ be the vertex
set of a component of $G[F]$. Since $F_0$ is an $S$-fragment and
$F_0\subseteq F$, it suffices to consider the case where $G[F]$ is connected.
Let $F'=V(G)\setminus(F\cup S)$. Since $\delta(G)\ge k+1$,
$E(G[F])\ne\emptyset$ and $E(G[F'])\ne\emptyset$. In both cases,
for every $xy\in E(G)$ we have $N_G(x)\cap N_G(y)=\emptyset$ and
$d_G(x)+d_G(y)\ge2k+m$. For $A\in\{F,F'\}$ and $xy\in E(G[A])$,
we have $2k+m\le d_G(x)+d_G(y)=|N_G(x)\cup N_G(y)|\le |A|+k$.
Hence $\min\{|F|,|F'|\}\ge k+m$.

Let $q=k+m$ and let $G_1,\ldots,G_q$ be copies of $G[F\cup S]$ with
$V(G_i)=F_i\mathbin{\dot\cup}S$, where $F_i$ corresponds to $F$.
Identify the copies of each $s\in S$ and let $F_i\cap F_j=\emptyset$
for $i\ne j$. Let $G^*=\bigcup_{i=1}^qG_i$ (see Figure~\ref{fig:copies}).
Then $G^*$ is bipartite in (i) and triangle-free in (ii).
For $v\in F_i$, $d_{G^*}(v)$ equals the degree of the corresponding
vertex of $F$ in $G$. For $s\in S$ we have
$N_{G^*}(s)\cap F_i\ne\emptyset$ for every $i$, so $d_{G^*}(s)\ge k+m$.

\begin{figure}[!htb]
\centering
\begin{tikzpicture}[font=\small,line width=.55pt,
  piece/.style={draw,rounded corners=3pt,minimum height=.71cm,minimum width=1.64cm},
  cut/.style={piece,fill=black!15}]
 \node[piece] (f) at (0,0) {$F$};
 \node[cut] (s) at (2.25,0) {$S$};
 \node[piece] (g) at (4.50,0) {$F'$};
 \draw (f)--(s)--(g);
 \node at (2.25,-.96) {$G$};
 \draw[->,line width=.65pt] (5.90,0)--(7.10,0);
 \node[cut,minimum width=1.36cm] (a) at (10.50,0) {$S$};
 \node[piece] (a1) at (8.36,.62) {$F_1$};
 \node[piece] (a2) at (8.36,-.62) {$F_2$};
 \node[piece] (a3) at (12.64,.62) {$F_3$};
 \node[piece] (a4) at (12.64,-.62) {$F_4$};
 \foreach \z in {a1,a2,a3,a4} \draw (a)--(\z);
 \node at (10.50,-.96) {$G^*$};
\end{tikzpicture}
\caption{The construction of $G^*$ for $q=4$.}
\label{fig:copies}
\end{figure}
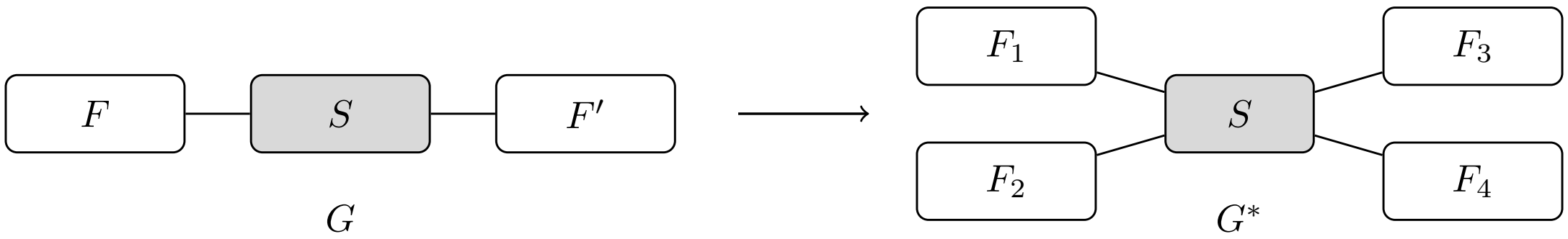

Let $C\subseteq V(G^*)$ with $|C|<k$. Since $q>|C|$, we have
$F_i\cap C=\emptyset$ for some $i$. Then $G^*[F_i\cup(S\setminus C)]$
is connected. For each $j$, let $B$ be the vertex set of a component
of $G^*[F_j\setminus C]$. If $N_{G^*}(B)\cap(S\setminus C)=\emptyset$,
then $N_{G^*}(B)\subseteq C\cap(F_j\cup S)$. Identifying $F_j$ with $F$
gives $|N_G(B)|<k$, contrary to $\kappa(G)=k$ since $F'\ne\emptyset$.
Thus $G^*-C$ is connected.

In (i), let $(V_0^*,V_1^*)$ be the bipartition of $G^*$ induced by
$(V_0,V_1)$ in each copy. By Theorem~\ref{th:bip}, there is an embedding
$f$ of $T$ in $G^*$ with $f(A_i)\subseteq V_i^*$ for $i=0,1$ and
$\kappa(G^*-f(T))\ge k$. Let $T'=f(T)$. In (ii), if $k\ge2$, then by Theorem~\ref{thm:ln-tf},
$G^*$ contains a subtree $T'\cong T$ with $\kappa(G^*-T')\ge k$.
If $k=1$, then by Theorem~\ref{thm:dt}, we can choose $T'\cong T$ with $G^*-T'$ connected. Since $|V(G^*)|-m\ge2$,
we have $\kappa(G^*-T')\ge1$.

In either case, since $|F_i|>m$ for every $i$ and
$e_{G^*}(F_i,F_j)=0$ for $i\ne j$, we have $|S\setminus T'|\ge k$.
Thus $S\cap T'=\emptyset$. Since $T'$ is connected, we may assume
$T'\subseteq F_1$ and identify $F_1$ with $F$.

Since $|F'|\ge k+m$, we have $|V(G-T')|\ge k+1$.
Suppose that $(D,C,E)$ is a separation of $G-T'$ with $D\ne\emptyset$,
$E\ne\emptyset$ and $|C|<k$. If $D\cap F\ne\emptyset$ and
$E\cap F'\ne\emptyset$, then $k\le |N_{G^*-T'}(D\cap F)|\le |C\cap F|+|S\setminus E|$ and $k\le |N_G(E\cap F')|\le |C\cap F'|+|S\setminus D|$.
Indeed, $N_{G^*-T'}(D\cap F)$ separates $D\cap F$ from $F_2$ in $G^*-T'$
and $N_G(E\cap F')$ separates $E\cap F'$ from $F$ in $G$.
Since $|S\setminus E|+|S\setminus D|=|S|+|S\cap C|$, summing gives $2k\le |C|+|S|<2k$.
Thus $D\cap F=\emptyset$ or $E\cap F'=\emptyset$.
By symmetry, $E\cap F=\emptyset$ or $D\cap F'=\emptyset$.
Since $F\setminus(T'\cup C)\ne\emptyset$ and $F'\setminus C\ne\emptyset$,
we have $D\subseteq S$ or $E\subseteq S$. By symmetry, we may assume $D\subseteq S$.

In (i), $|N_G(v)\cap T'|\le |A_{1-i}|$ for every $v\in V_i\setminus T'$.
In (ii), $|N_G(v)\cap T'|\le m-1$ for every $v\in V(G)\setminus T'$,
since $G$ is triangle-free and $E(T')\ne\emptyset$.
Thus $\delta(G-T')\ge k>|C|$. Since $D\ne\emptyset$ and $e_G(D,E)=0$,
we have $E(G[D])\ne\emptyset$. Let $xy\in E(G[D])$.
Then $N_{G-T'}(x)\cap N_{G-T'}(y)=\emptyset$ and
$N_{G-T'}(x)\cup N_{G-T'}(y)\subseteq S\cup C$. Hence
$2k\le |S|+|C|<2k$, a contradiction.
\end{proof}

\Needspace{7\baselineskip}
Theorem~\ref{th:bip} gives an affirmative answer to the following question
when $G$ is bipartite.

\begin{question}[Chu, Fujita, Park and Ryu~\cite{CFPR}]\label{qu:tf}
Let $k\ge1$, let $T$ be a tree with bipartition $(A_0,A_1)$, and let
$t=\max\{|A_0|,|A_1|\}$. If $G$ is a $k$-connected triangle-free graph
with $\delta(G)\ge k+t$, does $G$ contain a subtree $T'\cong T$
such that $\kappa(G-V(T'))\ge k$?
\end{question}

\section*{Declaration of generative AI and AI-assisted technologies}
The author used ChatGPT (OpenAI) to help develop and check the proofs,
including the random ordering argument in Appendix~\ref{app:proof},
and to edit the English text.

\Needspace{8\baselineskip}

\Needspace{10\baselineskip}
\appendix
\section{Proof of Lemma~\ref{lem:tree}}\label{app:proof}

Root $T$ at a vertex of $P$. We first embed a subtree $T'$ containing $P$
in $L[U]$ and then set $f(z)=z$ for $z\in V(T)\setminus V(T')$.
Since $T-P\subseteq L$, it suffices to ensure that $f(x)y\in E(L)$
whenever $x\in V(T')$ and $y$ is a child of $x$ outside $T'$.
We use the following definition of Liu and Ning~\cite{LN}.

Let $T$ be a tree rooted at $r$ and let $K$ be a graph.
For each $v\in V(K)$, let $M(v)\subseteq V(T)\setminus\{r\}$.
Let $\operatorname{ch}_T(x)$ denote the set of children of $x$ in $T$.
An embedding $f$ of a subtree $T'$ of $T$ in $K$ is a \emph{permitted embedding}
of $T$ if $r\in V(T')$ and $\operatorname{ch}_T(x)\cap M(f(x))\subseteq V(T')$
for each $x\in V(T')$.

\begin{lemma}\label{lem:bip-permitted}
Let $(A_0,A_1)$ be the bipartition of $T$ with $r\in A_0$.
Let $K$ be a bipartite graph with bipartition $(U_0,U_1)$ and $|V(K)|\ge1$.
If $M(v)\subseteq A_{1-i}\setminus\{r\}$ and $d_K(v)\ge |M(v)|+i$
for every $v\in U_i$, $i=0,1$, then $T$ has a permitted embedding
$f$ in $K$ with $f(r)\in U_0$.
\end{lemma}

\begin{proof}
Let $H_j=\{x\in V(T):\operatorname{dist}_T(r,x)=j\}$ for $j\ge0$, and
let $h$ be the height of $T$. We first choose pairwise disjoint sets
$D_j\subseteq U_{j\bmod 2}$, $0\le j\le h$, such that $|D_0|=1$ and
\begin{equation}\label{eq:layers}
 |N_K(v)\cap D_{j+1}|\ge |M(v)\cap H_{j+1}|
 \qquad (v\in D_j,\ 0\le j<h).
\end{equation}

Let $\pi$ be a uniformly random ordering of the pairs $(v,j)$ with
$0\le j\le h$ and $v\in U_{j\bmod 2}$. Write $a\prec_\pi b$ if $a$ precedes
$b$ in $\pi$. Let $p_j(v)$ be the last of the pairs
$(v,j),(v,j+2),\ldots$ in $\pi$, where the second coordinate is at most $h$.
For $v\in U_i$, put $b_{-1}(v)=0$ and
$b_j(v)=i+|M(v)\cap\bigcup_{\ell=0}^j H_\ell|$ for $j\ge0$.
We claim that with positive probability
\begin{equation}\label{eq:rank}
 |\{w\in N_K(v):p_{j+1}(w)\prec_\pi(v,j)\}|=b_{j+1}(v)
 \qquad (v\in U_{j\bmod 2},\ 0\le j<h).
\end{equation}

To generate $\pi$, insert the pairs in decreasing order of $j$, with ties
settled in advance. At each step choose a position uniformly at random.
When $(v,j)$ is inserted with $j<h$, the pairs $p_{j+1}(w)$ for
$w\in N_K(v)$ are already determined. Since $0\le b_{j+1}(v)\le d_K(v)$,
at least one position gives~\eqref{eq:rank} for $(v,j)$.
No later insertion changes the relative order of these pairs and $(v,j)$.
At each step the conditional probability of success given all preceding choices is positive.
Since there are finitely many steps,
\eqref{eq:rank} holds for all such pairs with positive probability.

Fix such an ordering. Since $d_K(v)\ge1$ for $v\in U_1$, we have
$U_0\ne\emptyset$. Let $I$ be the shortest initial segment of $\pi$
containing $p_0(u)$ for some $u\in U_0$. Let $Y_{-2}=Y_{-1}=\emptyset$,
$Y_j=\{v\in U_{j\bmod 2}:p_j(v)\in I\}$ and $D_j=Y_j\setminus Y_{j-2}$
for $0\le j\le h$. Then $D_0=\{u\}$. Since $Y_{j-2}\subseteq Y_j$
and $U_0\cap U_1=\emptyset$, the sets $D_j$ are pairwise disjoint.

Let $v\in D_j$ with $j<h$. Since $(v,j)\in I$, \eqref{eq:rank} gives
$|N_K(v)\cap Y_{j+1}|\ge b_{j+1}(v)$. If $j\ge2$, then
$(v,j-2)\notin I$, since $p_j(v)\in I$ and $p_{j-2}(v)\notin I$.
Applying~\eqref{eq:rank} to $(v,j-2)$ gives
$|N_K(v)\cap Y_{j-1}|\le b_{j-1}(v)$. For $j=0$, we have
$|N_K(v)\cap Y_{-1}|=0=b_{-1}(v)$. For $j=1$, we have
$|N_K(v)\cap Y_0|\le |Y_0|=1=b_0(v)$.
Since $D_{j+1}=Y_{j+1}\setminus Y_{j-1}$ and $M(v)\cap H_j=\emptyset$,
we obtain $|N_K(v)\cap D_{j+1}|\ge b_{j+1}(v)-b_{j-1}(v)=|M(v)\cap H_{j+1}|$,
as required in~\eqref{eq:layers}.

We prove by induction on $|V(T)|$ that for any pairwise disjoint sets
$D_0,\ldots,D_h\subseteq V(K)$ satisfying~\eqref{eq:layers} with $D_0=\{u\}$, there is
a permitted embedding $f$ of $T$ in $K$, defined on a subtree $T'$, such
that $f(r)=u$ and $f(V(T')\cap H_j)\subseteq D_j$ for $0\le j\le h$.
Here $K$ and the sets $M(v)\subseteq V(T)\setminus\{r\}$ are arbitrary.

If $M(u)\cap H_1=\emptyset$, take $V(T')=\{r\}$ and $f(r)=u$.
Otherwise let $y\in M(u)\cap H_1$. Let $T_1$ and $T_2$ be the components
of $T-ry$ containing $y$ and $r$, respectively, rooted at these vertices.
Put $D_{h+1}=\emptyset$. Since $H_{h+1}=\emptyset$, \eqref{eq:layers}
also holds for $j=h$. For $v\in D_j$, let
$N^+(v)=N_K(v)\cap D_{j+1}$ and $q(v)=|M(v)\cap H_{j+1}\cap V(T_1)|$.
Then $q(u)=1$ and $q(v)\le |N^+(v)|$ by~\eqref{eq:layers}.

As in the proof of~\eqref{eq:rank}, insert the vertices of $D_h,\ldots,D_0$
in this order. Since $N^+(v)\subseteq D_{j+1}$ for $v\in D_j$, we can
choose an ordering $\sigma$ of $\bigcup_{j=0}^h D_j$ with
$|\{w\in N^+(v):w\prec_\sigma v\}|=q(v)$ for every $v$.
Let $B=\{v\in\bigcup_{j=0}^hD_j:v\prec_\sigma u\}$.
Since $q(u)=1$, $N^+(u)\cap B=\{w\}$ for some $w\in D_1$.

If $v\in B$, then $|N^+(v)\cap B|\ge q(v)$. If $v\in D_j\setminus B$,
then $|N^+(v)\cap B|\le q(v)$ and hence
\begin{equation}\label{eq:split}
 |N^+(v)\setminus B|\ge |N^+(v)|-q(v)
 \ge |M(v)\cap H_{j+1}\cap V(T_2)|.
\end{equation}

Let $r_1=y$, $r_2=r$ and $M_i(v)=M(v)\cap(V(T_i)\setminus\{r_i\})$
for $i=1,2$. For $T_1$, take $\{w\}$ at level $0$ and $D_{j+1}\cap B$
at each level $j\ge1$. Since level $j$ of $T_1$ is $H_{j+1}\cap V(T_1)$,
$|N^+(v)\cap B|\ge q(v)$ for $v\in B$ gives~\eqref{eq:layers} for $T_1$.
For $T_2$, take $D_j\setminus B$ at each level $j$. Since level $j$ of
$T_2$ is $H_j\cap V(T_2)$, \eqref{eq:split} gives~\eqref{eq:layers} for $T_2$.

By induction, each $T_i$ has a permitted embedding $f_i$ with respect
to $M_i$ on a subtree $T'_i$, where $f_1(y)=w$ and $f_2(r)=u$.
Since $f_1(V(T'_1))\subseteq B$, $f_2(V(T'_2))\cap B=\emptyset$ and
$uw\in E(K)$, the map $f=f_1\cup f_2$ embeds $T'=(T'_1\cup T'_2)+ry$ in $K$.
By the choice of the level sets, $f(V(T')\cap H_j)\subseteq D_j$ for all $j$.
Since $f_1$ and $f_2$ are permitted and
$\operatorname{ch}_T(r)\cap V(T_1)=\{y\}\subseteq V(T'_1)$, $f$ is also
permitted. This completes the induction and proves the lemma.
\end{proof}

\begin{proof}[Proof of Lemma~\ref{lem:tree}]
Root $T$ at $r\in V(P)$. By symmetry, we may assume $r\in A_0$. Let $K=L[U]$ and
$U_i=U\cap B_i$ for $i=0,1$. For $v\in U_i$ let
$M(v)=A_{1-i}\setminus(\{r\}\cup(N_L(v)\cap X))$.
Since $N_L(v)\cap X\subseteq A_{1-i}$, $r\notin X$ and $r\in A_0$,
we have $|M(v)|=|A_{1-i}|-|N_L(v)\cap X|-i$. Hence
$d_K(v)=d_L(v)-|N_L(v)\cap X|\ge |M(v)|+i$.
By Lemma~\ref{lem:bip-permitted}, $T$ has a permitted embedding $f$ in $K$
defined on a subtree $T'$ with $f(r)\in U_0$.
Thus $f(V(T')\cap A_i)\subseteq U_i$ for $i=0,1$.

For each $x\in V(T')$ and each $y\in\operatorname{ch}_T(x)\cap V(P)$, we have
$y\in M(f(x))$ and hence $y\in V(T')$, since $f$ is permitted.
As $P$ is connected and $r\in V(P)$, we have $V(P)\subseteq V(T')$.
Let $f(z)=z$ for each $z\in V(T)\setminus V(T')$. Since $X\cap U=\emptyset$,
$f$ is injective. The edges of $T-V(T')$ are preserved since $T-P\subseteq L$.
If $xy\in E(T)$ with $x\in V(T')$ and $y\notin V(T')$, then $y$ is a child
of $x$. Since $f$ is permitted, $y\notin M(f(x))$ and hence
$y\in N_L(f(x))\cap X$. Since $A_i\cap X\subseteq B_i$ for $i=0,1$,
we also have $f(A_i)\subseteq B_i$ for $i=0,1$. Thus $f$ is the required embedding.
\end{proof}
\end{document}